\documentclass[11pt]{amsart}
\usepackage[T1]{fontenc}
\usepackage[utf8]{inputenc}
\usepackage{lmodern}
\usepackage[margin=1in]{geometry}
\usepackage{amsmath,amssymb,amsthm,mathtools}
\usepackage{microtype}
\usepackage{xcolor}
\usepackage{hyperref}
\usepackage{newtx}

\hypersetup{colorlinks=true,linkcolor=blue!45!black,citecolor=blue!45!black,
 urlcolor=blue!45!black,pdftitle={A family of shrinking tori of Lagrangian mean curvature flow}}
\newtheorem{theorem}{Theorem}[section]
\newtheorem{proposition}[theorem]{Proposition}
\newtheorem{lemma}[theorem]{Lemma}
\newtheorem{corollary}[theorem]{Corollary}
\theoremstyle{remark}
\newtheorem{remark}[theorem]{Remark}
\newcommand{\C}{\mathbb C}
\newcommand{\R}{\mathbb R}
\newcommand{\HH}{\mathbf H}
\title{A family of shrinking tori of Lagrangian mean curvature flow}
\dedicatory{In memory of Professor Wei-Yue Ding on the eightieth anniversary of his birth.}

\author{Jingyi Chen}
\address{Department of Mathematics, The University of British Columbia,
Vancouver, BC, Canada}
\email{jychen@math.ubc.ca}
\thanks{J. Chen is partially supported by NSERC Discovery Grant GR010074.}


\date{}
\begin{document}
\begin{abstract}
For every pair of distinct coprime positive integers $m$ and $n$, we
construct infinitely many pairwise unitarily incongruent compact
immersed Lagrangian self-shrinking tori in $\C^2$ invariant under
the circle action with weights $(m,n)$.
To our knowledge, these examples are new.
\end{abstract}
\maketitle

\section{Introduction}

In this note, we construct compact immersed Lagrangian
self-shrinkers in $\C^2$ for the mean curvature flow.
A self-shrinker with centre at the origin and normalized scale is a
smooth immersion $F:\Sigma\to\C^2$ satisfying
\begin{equation}\label{eq:shrinker}
 \HH+\tfrac12F^\perp=0.
\end{equation}
Here the ambient metric
is Euclidean, $\HH$ is the trace of the second fundamental form,
and $F^\perp$ is the normal component of the position vector.

\begin{theorem}\label{thm:main}
For every pair of distinct coprime positive integers $m,n$, there
exist infinitely many smooth compact immersed Lagrangian
self-shrinking tori in $\C^2$ with pairwise unitarily incongruent
images, invariant under the circle action with weights $(m,n)$.
\end{theorem}

The constructed tori have self-intersections along circle
orbits, are nonflat, and are not Hamiltonian stationary.
By Corollary~\ref{cor:known-examples}, they are not unitarily
congruent to the known compact examples represented by the
following models:
\begin{enumerate}
\item \emph{Products of planar shrinking curves \cite{AL86}.}
\item \emph{Anciaux and Castro--Lerma tori \cite{An06,CL10}.}
\item \emph{Real-quadric constructions \cite{JLT10,Kon19,LW10,Nak13,Yam16}.}
\end{enumerate}

Our construction uses the circle action with weights $(m,n)$,
\[
 A_t(z_1,z_2)=(e^{imt}z_1,e^{int}z_2),
 \quad t\in S^1=\R/(2\pi\mathbb Z),
\]
which rotates the two complex coordinates with angular speeds $m$ and $n$.
The construction takes place in a real three-dimensional ellipsoidal
hypersurface of $\C^2$, preserved by the circle action. The region where both complex coordinates
are nonzero has an open cylinder as its orbit space.
The cylinder is diffeomorphic to the product of an open interval
of values of $|z_1|^2$ and a circle parametrized by the invariant
angle $n\arg z_1-m\arg z_2$ modulo $2\pi$. 
The key point is to construct closed geodesics on this orbit
cylinder with respect to the Riemannian metric determined by the
Gaussian area functional. Taking the full circle orbit over each
point of such a geodesic gives an immersed torus in $\C^2$.

\section{Construction of the shrinking tori}\label{sec:closing}

Let $\langle\cdot,\cdot\rangle$ denote the Euclidean inner product
on $\C^2$. The standard complex structure is $Jz=iz$ for
$z\in\C^2$, and the standard symplectic form is
$\omega(U,V)=\langle JU,V\rangle$.
For a Lagrangian immersion $F$ with induced metric $g$, the
mean-curvature one-form is $\alpha(V)=\langle\HH,J\,dF(V)\rangle$.
The immersion is Hamiltonian stationary when
$\operatorname{div}_g(\alpha^\sharp)=0$, where $\alpha^\sharp$
is the vector field metrically dual to $\alpha$ with respect to $g$.

Fix coprime positive integers $m,n$ and set
\begin{equation}\label{eq:weight-notation}
 \begin{gathered}
 C=2(m+n),\quad L=C/m,\quad B(x)=(C-mx)/n,\\
 R(x)=x+B(x),\quad D(x)=m^2x+n^2B(x),\quad 0<x<L.
 \end{gathered}
\end{equation}
Consider the part of the ellipsoid on which both coordinates are
nonzero,
\[
 \mathcal E_{m,n}^{*}
 =\big\{(z_1,z_2)\in\C^2:m|z_1|^2+n|z_2|^2=C,\ z_1z_2\ne0\big\}.
\]
The circle action is free there because $m,n$ are coprime. Its
orbit space is
\[
 Q=\mathcal E_{m,n}^{*}/S^1
 \cong(0,L)\times\R/(2\pi\mathbb Z),
\]
with coordinates
\[
 x=|z_1|^2,\quad [\psi]=[n\arg z_1-m\arg z_2].
\]
The coordinate $[\psi]$ is constant along each circle orbit.
The restriction
$z_1z_2\ne0$ is equivalent to $0<x<L$, so both $x$ and $B(x)$
are positive. On this ellipsoid, $R(x)$ is the squared distance
from the origin, and $D(x)$ is the squared speed of the circle
orbit $t\mapsto A_t(z)$.

Choose integers $a,b$ with $na-mb=1$. The quotient map has the
global section
\[
 \sigma(x,[\psi])=
 \bigl(\sqrt{x}\,e^{ia\psi},\sqrt{B(x)}\,e^{ib\psi}\bigr).
\]
The conditions $a,b\in\mathbb Z$ and $na-mb=1$ ensure that
$\sigma$ is well defined and smooth, with
$\pi\circ\sigma=\mathrm{id}_Q$, where
$\pi:\mathcal E_{m,n}^{*}\to Q$ is the quotient map. Every
$z\in\mathcal E_{m,n}^{*}$ lies in the orbit of $\sigma(\pi(z))$,
and the orbit parameter is unique by freeness of the action. Consequently,
$\Phi(q,t)=A_t\sigma(q)$ defines a diffeomorphism
$\Phi:Q\times S^1\to\mathcal E_{m,n}^{*}$.

Let $I\subset\R$ be an open interval
and let $\gamma:I\to Q$, $\gamma(s)=(x(s),[\psi(s)])$, be a smooth
curve. Set $\widetilde\gamma=\sigma\circ\gamma$. Applying the circle
action to this lift defines a map $F:I\times S^1\to\C^2$ by
\begin{equation}\label{eq:weighted-circle-ansatz}
 \begin{aligned}
 F(s,t)&=(F_1(s,t),F_2(s,t))=A_t\widetilde\gamma(s)\\
       &=\left(\sqrt{x(s)}\,e^{i(a\psi(s)+mt)},
              \sqrt{B(x(s))}\,e^{i(b\psi(s)+nt)}\right).
 \end{aligned}
\end{equation}
Here $\psi$ denotes any local real-valued lift of the angular
coordinate. Both $F$ and $\dot{\psi}$ are independent of this
choice, and $F(s,t+u)=A_uF(s,t)$.

We write $\dot{x}=dx/ds$ and $\dot{\psi}=d\psi/ds$; primes on
functions of $x$ denote differentiation with respect to $x$.

Suppose that $\gamma$ is regular. Let $g=F^*g_{\mathrm{Eucl}}$
be the pullback of the Euclidean metric on $\C^2$ to
$I\times S^1$. Differentiating \eqref{eq:weighted-circle-ansatz}
and using $na-mb=1$ gives
\begin{equation}\label{eq:induced-metric}
 \begin{gathered}
 g_{ss}=\frac{D}{4n^2xB}\dot{x}^2+(a^2x+b^2B)\dot{\psi}^2,
 \quad g_{st}=(amx+bnB)\dot{\psi},\quad g_{tt}=D,\\
 \det g=\frac{D^2}{4n^2xB}\dot{x}^2+xB\dot{\psi}^2>0.
 \end{gathered}
\end{equation}
Thus $F$ is an immersion, and
\[
 F^*\omega=\omega(F_s,F_t)\,ds\wedge dt
 =\frac12\frac{d}{ds}\bigl(mx(s)+nB(x(s))\bigr)\,ds\wedge dt=0,
\]
since $mx+nB=C$. Hence $F$ is Lagrangian.
Also,
\[
 |F|^2=x+B(x)=R(x).
\]
Since $R(x)=C/n+(n-m)x/n$, if $m\ne n$ and $x$ is
nonconstant, the image is not contained in any sphere centred
at the origin.

Let $\iota:\mathcal E_{m,n}^{*}\hookrightarrow\C^2$ be the inclusion
and equip $\mathcal E_{m,n}^{*}$ with the induced Riemannian metric
$\iota^*g_{\mathrm{Eucl}}$. The circle action preserves this metric,
so the quotient $Q$ carries a Riemannian metric $g_0$ for which
$\pi:\mathcal E_{m,n}^{*}\to Q$ is a Riemannian submersion.
The squared norm of the component of $F_s$ orthogonal to $F_t$ is
\[
 g_{ss}-\frac{g_{st}^2}{g_{tt}}=\frac{\det g}{D}.
\]
Since $d\pi(F_s)=\dot\gamma$, substitution from
\eqref{eq:induced-metric} gives the quotient metric
\[
 g_0=\frac{D}{4n^2xB}\,dx^2+\frac{xB}{D}\,d\psi^2.
\]

Multiplying the determinant identity in \eqref{eq:induced-metric}
by $e^{-R/2}$ gives
\begin{equation}\label{eq:weighted-circle-area}
 e^{-|F|^2/2}\det g=E(x)\dot{x}^2+G(x)\dot{\psi}^2,
\end{equation}
where $E,G$ are the coefficients of the reduced metric on $Q$,
\begin{equation}\label{eq:weighted-circle-metric}
 \widehat g=E(x)\,dx^2+G(x)\,d\psi^2,\quad
 E(x)=e^{-R(x)/2}\frac{D(x)^2}{4n^2xB(x)},\quad
 G(x)=e^{-R(x)/2}xB(x).
\end{equation}
Comparing the coefficients gives
\[
 \widehat g=e^{-R/2}D\,g_0.
\]
Taking square roots in \eqref{eq:weighted-circle-area} and
integrating in $t$ shows that the Gaussian area
$\int_{I\times S^1}e^{-|F|^2/4}\,d\mu_g$ equals $2\pi$ times
the $\widehat g$-length of $\gamma$. Here $d\mu_g$ is the area
measure of the induced metric, so the area is counted with multiplicity.

The curve $\gamma(s)=(x(s),[\psi(s)])$ is a geodesic of
$(Q,\widehat g)$ precisely when
\begin{equation}\label{eq:geodesic-equations}
 \ddot{x}=-\frac{E'}{2E}\dot{x}^2+\frac{G'}{2E}\dot{\psi}^2,
 \quad \ddot{\psi}=-\frac{G'}G\dot{x}\dot{\psi}.
\end{equation}
For a unit-speed geodesic, these equations give
\begin{equation}\label{eq:weighted-circle-first-integrals}
 G(x)\dot{\psi}=c,\quad E(x)\dot{x}^2+G(x)\dot{\psi}^2=1,\quad
 \dot{x}^2=\frac{G(x)-c^2}{E(x)G(x)},
\end{equation}
where $c\in\R$ is constant.

The function $G$ defined in \eqref{eq:weighted-circle-metric}
satisfies
\[
 G'(x)=e^{-R(x)/2}\frac{D(x)(2-x)}{2n^2}.
\]
It extends smoothly to $[0,L]$ and is strictly increasing on
$(0,2)$ and strictly decreasing on $(2,L)$, with
\[
 G(0)=G(L)=0,\quad G(2)=4e^{-2}=:M.
\]
For each $0<c<2/e$, the equation $G(x)=c^2$ has exactly two
simple roots $x_-(c)$ and $x_+(c)$ in $(0,L)$:
\[
 0<x_-(c)<2<x_+(c)<L.
\]

For $0<c<2/e$, define $P(c)$ and $\Theta_{m,n}(c)$ by the
improper integrals
\begin{equation}\label{eq:period-and-angle}
 \begin{gathered}
 P(c)=2\int_{x_-(c)}^{x_+(c)}\sqrt{\frac{EG}{G-c^2}}\,dx,\\
 \Theta_{m,n}(c)=2\int_{x_-(c)}^{x_+(c)}
     \frac{c\sqrt E}{\sqrt G\sqrt{G-c^2}}\,dx.
 \end{gathered}
\end{equation}
For the geodesics constructed below, $P(c)$ is a period of $x$,
and $\Theta_{m,n}(c)$ is the increase of a smooth real-valued
lift $\psi$ of the quotient angle $[\psi]$ over that period.

\begin{lemma}\label{lem:smooth-geodesics}
For each $0<c<2/e$, the integrals in \eqref{eq:period-and-angle}
converge, and there exists a smooth unit-speed geodesic
$\gamma:\R\to(Q,\widehat g)$, $\gamma(s)=(x(s),[\psi(s)])$,
with $G(x)\dot{\psi}=c$. Writing $P=P(c)$ and $x_\pm=x_\pm(c)$,
its coordinates satisfy
\[
 x(s+P)=x(s),\qquad
 \psi(s+P)=\psi(s)+\Theta_{m,n}(c)\quad(s\in\R).
\]
The function $x$ has range $[x_-,x_+]$, with
$x(0)=x_-$, $x(P/2)=x_+$, $\dot{x}>0$ on $(0,P/2)$,
and $\dot{x}<0$ on $(P/2,P)$.
Moreover, $\Theta_{m,n}:(0,2/e)\to\R$ is continuous and satisfies
\begin{equation}\label{eq:weighted-circle-angle-limits}
 \lim_{c\downarrow0}\Theta_{m,n}(c)=\pi(m+n),\quad
 \lim_{c\uparrow2/e}\Theta_{m,n}(c)
       =2\pi\sqrt{\frac{m^2+n^2}{2}}.
\end{equation}
\end{lemma}

\begin{proof}
Since the roots $x_-,x_+$ are simple, we can write
\[
 G(x)-c^2=(x-x_-)(x_+-x)h(x),
\]
where $h$ is smooth near $[x_-,x_+]$, with
\[
 h(x_-)=\frac{G'(x_-)}{x_+-x_-}>0,\qquad
 h(x_+)=-\frac{G'(x_+)}{x_+-x_-}>0.
\]
Since $G-c^2>0$ on $(x_-,x_+)$, we have $h>0$ on $[x_-,x_+]$.
Each integrand in
\eqref{eq:period-and-angle} is bounded by a constant multiple of
$((x-x_-)(x_+-x))^{-1/2}$, proving convergence of both improper integrals.
Define
\[
 X(u)=\frac{x_-+x_+}{2}-\frac{x_+-x_-}{2}\cos u,
 \quad w(u)=\sqrt{\frac{E(X(u))G(X(u))}{h(X(u))}}.
\]
The function $w$ is smooth, positive, and $2\pi$-periodic. Its
primitive $S(u)=\int_0^u w(v)\,dv$ is a smooth increasing
bijection of $\R$, with smooth inverse $U$. The symmetry
$w(2\pi-u)=w(u)$ and the substitution $x=X(u)$ on $(0,\pi)$ give
$\int_0^{2\pi}w(u)\,du=P(c)$. Define
\[
 x(s)=X(U(s)),\quad
 \psi(s)=\int_0^{U(s)}\frac{cw(u)}{G(X(u))}\,du.
\]
The identity $S(u+2\pi)=S(u)+P$ gives the periodicity of $x$.
The same symmetry gives $S(\pi)=P/2$.
The signs of $dX/du$, together with $dS/du=w(u)>0$,
give the asserted range of $x$ and the signs of $\dot{x}$.
They also show that $\dot{x}(s)=0$ precisely for
$s\in(P/2)\mathbb Z$.
These functions satisfy \eqref{eq:weighted-circle-first-integrals},
whose derivatives where $\dot{x}\ne0$ give
\eqref{eq:geodesic-equations}; continuity extends these equations
to every $s\in\R$. At a zero of $\dot{x}$, the first integrals give
$G\dot{\psi}^2=1$, so the first equation in
\eqref{eq:geodesic-equations} gives $\ddot{x}=G'/(2EG)$.
Since $G'(x_-)>0$ and $G'(x_+)<0$, this proves
$\ddot{x}(0)>0$ and $\ddot{x}(P/2)<0$.

Using $x$ as the integration variable for $0<s<P/2$ and
the symmetry $x(P-s)=x(s)$ gives
$\psi(P)-\psi(0)=\Theta_{m,n}(c)$ by \eqref{eq:period-and-angle}.
Since $\dot{\psi}=c/G(x)$ is $P$-periodic, its integral over
$[s,s+P]$ is independent of $s$, proving the stated identity
for $\psi(s+P)$.

Write $G_{m,n}$ for $G$ when its dependence on the weights
needs to be indicated. Let $X_{m,n}:[0,M]\to[0,2]$ be the
inverse of the restriction of $G_{m,n}$ to $[0,2]$. Set
\[
 A_{m,n}=e^{-2}\frac{m^2+n^2}{2n^2},\quad
 K_{m,n}(y)=\frac{n\sqrt{M-y}}{2-X_{m,n}(y)}\quad(0\le y<M),
 \quad K_{m,n}(M)=n\sqrt{A_{m,n}}.
\]
Differentiation of $G$, followed by l'H\^opital's rule, gives
\[
 \lim_{x\to2}\frac{M-G(x)}{(2-x)^2}=A_{m,n}.
\]
Consequently $K_{m,n}$ extends continuously to $M$. The sum
$K=K_{m,n}+K_{n,m}$ is continuous on $[0,M]$ and satisfies
\[
 K(0)=\frac{\sqrt M(m+n)}2,\quad
 K(M)=\sqrt M\sqrt{\frac{m^2+n^2}{2}}.
\]
We first substitute $y=G(x)$ separately on the two intervals
$[x_-,2]$ and $[2,x_+]$. The identities
\[
 \sqrt{\frac EG}=\frac{D}{2nxB},\qquad
 G'=\frac{GD(2-x)}{2n^2xB}
\]
show that the contribution from the first interval is
\[
 \begin{aligned}
 2\int_{x_-}^{2}\frac{c\sqrt E}{\sqrt G\sqrt{G-c^2}}\,dx
 &=2c\int_{c^2}^{M}
       \frac{n}{y(2-X_{m,n}(y))\sqrt{y-c^2}}\,dy\\
 &=2c\int_{c^2}^{M}
       \frac{K_{m,n}(y)}{y\sqrt{(M-y)(y-c^2)}}\,dy.
 \end{aligned}
\]
On the second interval, $G$ decreases from $M$ to $c^2$.
Reversing the integration limits replaces $n/(2-x)$ by
$n/(x-2)$. For $2<x<x_+$, we have
\[
 G_{m,n}(x)=G_{n,m}(B(x)),\quad
 B(x)=X_{n,m}(y),\quad
 \frac{n}{x-2}=\frac{m}{2-B(x)}.
\]
Thus this contribution is the same expression with $m,n$ interchanged.
Adding the two contributions gives
\[
 \Theta_{m,n}(c)=2c\int_{c^2}^{M}
       \frac{K(y)}{y\sqrt{(M-y)(y-c^2)}}\,dy.
\]
For fixed $0<c<\sqrt M$, make the further substitution
\[
 y=Y(c,v)=\frac{c^2M}{M\cos^2v+c^2\sin^2v},\qquad
 0\le v\le\frac\pi2.
\]
This maps $[0,\pi/2]$ increasingly onto $[c^2,M]$. For $0<v<\pi/2$,
\[
 \begin{aligned}
 Y-c^2&=\frac{c^2(M-c^2)\sin^2v}{M\cos^2v+c^2\sin^2v},\\
 M-Y&=\frac{M(M-c^2)\cos^2v}{M\cos^2v+c^2\sin^2v},\\
 \frac{\partial Y}{\partial v}
 &=\frac{2c^2M(M-c^2)\sin v\cos v}
        {(M\cos^2v+c^2\sin^2v)^2}>0.
 \end{aligned}
\]
Consequently,
\[
 \frac{2c\,\partial_vY}{Y\sqrt{(M-Y)(Y-c^2)}}
 =\frac4{\sqrt M}.
\]
Applying the substitution on compact subintervals of $(0,\pi/2)$
and then taking the limits at $0$ and $\pi/2$ gives
\begin{equation}\label{eq:regularized-angle}
 \Theta_{m,n}(c)=\frac4{\sqrt M}
              \int_0^{\pi/2}K(Y(c,v))\,dv.
\end{equation}
The value $Y(c,v)$ lies in $[0,M]$. As $c\downarrow0$, it tends
to $0$ for almost every $v$; as $c\uparrow\sqrt M=2/e$, it
tends to $M$. Since $K$ is continuous and bounded on $[0,M]$, dominated
convergence gives both limits and, by continuity of $Y(c,v)$
in $c\in(0,2/e)$, continuity of $\Theta_{m,n}$.
\end{proof}

For the geodesic $\gamma$ in Lemma~\ref{lem:smooth-geodesics},
the bounds $x(s)\ge x_-(c)>0$ and $B(x(s))\ge B(x_+(c))>0$
hold for every $s\in\R$. Since $|F_1|^2=x$ and $|F_2|^2=B(x)$,
the image of the associated immersion $F$ in
\eqref{eq:weighted-circle-ansatz} avoids both complex coordinate
lines $z_1=0$ and $z_2=0$.

\begin{lemma}
\label{lem:direct-shrinker}
For every geodesic constructed in Lemma~\ref{lem:smooth-geodesics},
the associated immersion $F$ in \eqref{eq:weighted-circle-ansatz}
satisfies \eqref{eq:shrinker} on $\R\times S^1$.
\end{lemma}

\begin{proof}
Superscript $\perp$ denotes the normal component.
The trace convention for mean curvature gives
\[
 \HH=\frac{1}{\det g}(g_{tt}F_{ss}-2g_{st}F_{st}+g_{ss}F_{tt})^\perp.
\]
Put $k(x)=amx+bnB(x)$ and define
\[
 \lambda=\left(\frac{DR'}2-D'\right)\dot{x},\qquad
 \mu=k'\dot{x}\dot{\psi}+k\ddot{\psi}-\frac{k\dot{\psi}R'\dot{x}}2.
\]
We claim that
\begin{equation}\label{eq:tangent-residual}
 g_{tt}F_{ss}-2g_{st}F_{st}+g_{ss}F_{tt}+\frac{\det g}{2}F
       =\lambda F_s+\mu F_t.
\end{equation}
To verify this identity, denote its left-hand side by $Z=(Z_1,Z_2)$.
The preceding bounds ensure that $F_1F_2\ne0$. Differentiating
\eqref{eq:weighted-circle-ansatz} gives
\[
 \frac{(F_1)_s}{F_1}=\frac{\dot{x}}{2x}+ia\dot{\psi},\qquad
 \frac{(F_2)_s}{F_2}=-\frac{m\dot{x}}{2nB}+ib\dot{\psi}.
\]
A second differentiation gives
\[
 \begin{aligned}
 \frac{(F_1)_{ss}}{F_1}
 &=\frac{\ddot{x}}{2x}-\frac{\dot{x}^2}{4x^2}-a^2\dot{\psi}^2
   +ia\left(\ddot{\psi}+\frac{\dot{x}\dot{\psi}}x\right),\\
 \frac{(F_2)_{ss}}{F_2}
 &=-\frac{m\ddot{x}}{2nB}-\frac{m^2\dot{x}^2}{4n^2B^2}
   -b^2\dot{\psi}^2
   +ib\left(\ddot{\psi}-\frac{m\dot{x}\dot{\psi}}{nB}\right).
 \end{aligned}
\]
Moreover, $(F_1)_t=imF_1$ and $(F_2)_t=inF_2$.

The relation $na-mb=1$ gives
\[
 \begin{aligned}
 Da^2-2amk+m^2(a^2x+b^2B)&=B(na-mb)^2=B,\\
 Db^2-2bnk+n^2(a^2x+b^2B)&=x(na-mb)^2=x.
 \end{aligned}
\]
Using these identities and \eqref{eq:induced-metric}, the real
parts are
\[
 \begin{aligned}
 \operatorname{Re}\frac{Z_1}{F_1}
 &=\frac{D}{2x}\ddot{x}
   -\left(\frac{D}{4x^2}+\frac{m^2D}{4n^2xB}\right)\dot{x}^2
   -B\dot{\psi}^2+\frac{\det g}{2}
   =\frac{\lambda\dot{x}}{2x},\\
 \operatorname{Re}\frac{Z_2}{F_2}
 &=-\frac{mD}{2nB}\ddot{x}
   -\left(\frac{m^2D}{4n^2B^2}+\frac{D}{4xB}\right)\dot{x}^2
   -x\dot{\psi}^2+\frac{\det g}{2}
   =-\frac{m\lambda\dot{x}}{2nB}.
 \end{aligned}
\]
For the last equalities, substitute $\ddot{x}$ from
\eqref{eq:geodesic-equations} and $\det g$ from
\eqref{eq:induced-metric}, using $mx+nB=2(m+n)$ and
\[
 \frac{E'}E=-\frac{R'}2+\frac{2D'}D-\frac1x+\frac{m}{nB},
 \qquad
 \frac{G'}E=\frac{2xB(2-x)}D.
\]
For the imaginary parts, the identities
$aD-mk=nB$ and $bD-nk=-mx$ give
\[
 \begin{aligned}
 \operatorname{Im}\frac{Z_1}{F_1}
 &=aD\ddot{\psi}+\frac{nB}{x}\dot{x}\dot{\psi}
   =a\lambda\dot{\psi}+m\mu,\\
 \operatorname{Im}\frac{Z_2}{F_2}
 &=bD\ddot{\psi}+\frac{m^2x}{nB}\dot{x}\dot{\psi}
   =b\lambda\dot{\psi}+n\mu.
 \end{aligned}
\]
Here the last equalities follow from the second geodesic equation,
written as
\[
 \ddot{\psi}=-\frac{G'}G\dot{x}\dot{\psi}
 =-\left(-\frac{R'}2+\frac1x-\frac{m}{nB}\right)
       \dot{x}\dot{\psi}.
\]
Therefore \eqref{eq:tangent-residual} holds.
Taking normal components annihilates its right-hand side and yields
$\HH+\tfrac12F^\perp=0$. No division by $\dot{x}$ occurs,
so the computation applies also at the points where $\dot{x}=0$.
\end{proof}

\begin{theorem}
\label{thm:weighted-circle-existence}
Fix distinct coprime positive integers $m,n$. For any coprime
positive integers $p,q$ satisfying
\begin{equation}\label{eq:weighted-circle-rational-range}
 \frac{m+n}{2}<\frac pq<\sqrt{\frac{m^2+n^2}{2}},
\end{equation}
there is $c\in(0,2/e)$ with $\Theta_{m,n}(c)=2\pi p/q$.
The corresponding map $F:\R\times S^1\to\C^2$ descends to a
smooth Lagrangian self-shrinking immersion on
\[
 T_c=\bigl(\R/(qP(c)\mathbb Z)\bigr)
       \times\bigl(\R/(2\pi\mathbb Z)\bigr).
\]
Its image has a self-intersection along a circle orbit, with
distinct tangent planes. Distinct values of $c$ for which the
corresponding geodesics are closed give unitarily incongruent
torus images. There are infinitely many such images for each
fixed pair $(m,n)$.
\end{theorem}

\begin{proof}
The interval in \eqref{eq:weighted-circle-rational-range} is
nonempty because $m\ne n$.
Lemma~\ref{lem:smooth-geodesics} and the intermediate
value theorem give a parameter $c$ with
$\Theta_{m,n}(c)=2\pi p/q$ for every fraction in
\eqref{eq:weighted-circle-rational-range}. The periodicity relations
in Lemma~\ref{lem:smooth-geodesics} give $\gamma(s+qP)=\gamma(s)$,
hence $F(s+qP,t)=F(s,t)$. Thus $F$ descends smoothly to the
compact torus $T_c$. Equation~\eqref{eq:induced-metric} and
the identity $F^*\omega=0$ show that the descended map is a Lagrangian immersion,
and Lemma~\ref{lem:direct-shrinker} gives
the shrinker equation.

The construction in Lemma~\ref{lem:smooth-geodesics} gives
$x(P-s)=x(s)$ for $0\le s\le P$.
The function $s\mapsto\psi(P-s)-\psi(s)$ is continuous on
$[0,P/2]$ and has values $\Theta=\Theta_{m,n}(c)$ at $s=0$
and $0$ at $s=P/2$. Since $\Theta>\pi(m+n)>2\pi$, there is
$s_1\in(0,P/2)$ such that, with $s_2=P-s_1$,
\[
 x(s_1)=x(s_2),\quad \psi(s_2)=\psi(s_1)+2\pi,\quad
 \dot{x}(s_2)=-\dot{x}(s_1)\ne0,\quad \dot{\psi}(s_2)=\dot{\psi}(s_1)>0.
\]
Thus $F(s_1,t)=F(s_2,t)$ for every $t$.
These points are distinct on $T_c$, since
$0<s_2-s_1<P\le qP$. If $F_s(s_2,t)$
belonged to the plane spanned by $F_s(s_1,t)$ and $F_t(s_1,t)$,
applying $d(|z_1|^2)$ at their common image point would force
the coefficient of $F_s(s_1,t)$ to be $-1$.
Thus there would be a real number $\mu$ such that
$F_s(s_2,t)=-F_s(s_1,t)+\mu F_t(s_1,t)$.
Comparing the angular components in the two complex coordinates gives
\[
 2a\dot{\psi}(s_1)=\mu m,\qquad 2b\dot{\psi}(s_1)=\mu n.
\]
Since $na-mb=1$, these identities imply
$2\dot{\psi}(s_1)=0$, a contradiction. Thus the tangent planes differ along
the common circle orbit.

The root $x_-(c)$ is strictly increasing with $c$, and
$x_+(c)$ is strictly decreasing, by strict
monotonicity of the two branches of $G$. Since
$R'=(n-m)/n$, the maximum squared distance from the origin is
\[
 \max|F|^2=
 \begin{cases}
  R(x_-(c)),&m>n,\\
  R(x_+(c)),&m<n.
 \end{cases}
\]
It strictly decreases with $c$ in either case. Unitary maps
preserve $|z|^2$, so distinct parameters give incongruent
images. The interval in \eqref{eq:weighted-circle-rational-range}
contains infinitely many rationals, and distinct values of
$\Theta_{m,n}(c)/(2\pi)$ require distinct parameters $c$.
\end{proof}

\begin{proof}[Proof of Theorem~\ref{thm:main}]
The result follows from Theorem~\ref{thm:weighted-circle-existence}
and the circle invariance of $F$.
\end{proof}

\begin{remark}\label{rem:equal-weights}
For equal weights $(m,n)=(1,1)$, the construction produces only
the Clifford torus $\{(z_1,z_2)\in\C^2:|z_1|=|z_2|=\sqrt2\}$,
up to unitary congruence.
\end{remark}

\section{Geometry of constructed tori and comparison with known examples}\label{sec:distinctions}

\begin{proposition}
\label{prop:geometry}
Every torus of Theorem~\ref{thm:weighted-circle-existence} is
nonflat and is not Hamiltonian stationary.
\end{proposition}

\begin{proof}
Since $\gamma$ has unit speed with respect to $\widehat g$,
equations~\eqref{eq:weighted-circle-area} and~\eqref{eq:weighted-circle-first-integrals}
give $\det g=e^{R/2}$. Let $K_g$ denote
the Gaussian curvature of the induced metric. The Gauss equation gives
\[
 K_g=\frac{\langle F_{ss}^\perp,F_{tt}^\perp\rangle-|F_{st}^\perp|^2}{\det g}.
\]
At $s=0$, we have $\dot{x}=0$, $\ddot{\psi}=0$, and
$\dot{\psi}=c/G>0$. By \eqref{eq:weighted-circle-ansatz} and
$na-mb=1$, the tangent plane is the real span of $(iF_1,0)$
and $(0,iF_2)$; hence the normal plane is the real span of
$(F_1,0)$ and $(0,F_2)$. Evaluating all quantities at $(0,t)$,
direct differentiation gives
\[
 \begin{aligned}
 F_{ss}&=\left(\left(\frac{\ddot{x}}{2x}-a^2\dot{\psi}^2\right)F_1,
             \left(-\frac{m\ddot{x}}{2nB}-b^2\dot{\psi}^2\right)F_2\right),\\
 F_{st}&=-\dot{\psi}(amF_1,bnF_2),\qquad
 F_{tt}=-(m^2F_1,n^2F_2).
 \end{aligned}
\]
These three vectors are normal. Using $|F_1|^2=x$ and
$|F_2|^2=B$, the terms containing $\dot{\psi}^2$ cancel, giving
\[
 \langle F_{ss},F_{tt}\rangle-|F_{st}|^2
 =\left(-\frac{m^2}{2}+\frac{mn}{2}\right)\ddot{x}
 =-\frac{m(m-n)}2\ddot{x}.
\]
Hence
\[
 K_g(0,t)=-\frac{m(m-n)\ddot{x}(0)}{2e^{R(x(0))/2}}\ne0.
\]
Here $m\ne n$ and $\ddot{x}(0)>0$ by Lemma~\ref{lem:smooth-geodesics}.
Writing the mean-curvature one-form as
$\alpha=\alpha_s\,ds+\alpha_t\,dt$, the shrinker equation and
the Lagrangian condition give
\[
 \alpha_s=\tfrac12(ax+bB)\dot{\psi},\quad
 \alpha_t=\tfrac12(mx+nB)=m+n.
\]
Using $G(x)\dot{\psi}=c$ gives
\[
 \sqrt{\det g}\,(\alpha^\sharp)^s
 =\frac{g_{tt}\alpha_s-g_{st}\alpha_t}{\sqrt{\det g}}
      =-\frac{(m-n)c}{2}e^{R/4}.
\]
All coefficients are independent of $t$. Using $R'=(n-m)/n$,
the coordinate formula for divergence gives
\begin{equation}\label{eq:weighted-circle-non-hsl}
 \begin{aligned}
 \operatorname{div}_g(\alpha^\sharp)
 &=e^{-R/4}\frac{d}{ds}\left(-\frac{(m-n)c}{2}e^{R/4}\right)\\
 &=\frac{(m-n)^2c}{8n}\,\dot{x}.
 \end{aligned}
\end{equation}
Since $\dot{x}(s)>0$ for $0<s<P/2$, $F$ is not Hamiltonian stationary.
\end{proof}

In the comparisons below, a regular closed planar curve is a
smooth periodic immersion $\R\to\C$. In (3), $(r_1,r_2)$ ranges
over the full real constraint set.

\begin{proposition}
\label{prop:weighted-circle-distinction}
No image in Theorem~\ref{thm:weighted-circle-existence} is
unitarily congruent to any of the following:
\begin{enumerate}
\item a product $\{(\gamma(s),\eta(t)):s,t\in\R\}$ of regular
closed planar curves;
\item a set of the form
$\{(w_1(u)\cos t,w_2(u)\sin t):u\in I,t\in\R\}$, where $I$
is a nonempty set and $w_1,w_2:I\to\C$ are arbitrary functions;
\item a set of the form
\[
 \{(r_1w_1(u),r_2w_2(u)):u\in I,\ r_1,r_2\in\R,
       \ \lambda_1r_1^2+\lambda_2r_2^2=C_0\},
\]
where $I$ is a nonempty set, $\lambda_1,\lambda_2,C_0$ are
nonzero real numbers, and $w_j:I\to\C\setminus\{0\}$ for $j=1,2$.
\end{enumerate}
\end{proposition}

\begin{proof}
Write $S$ for a constructed image and set
$\Lambda=\operatorname{diag}(m,n)$.
The construction gives
\[
 z^*\Lambda z=C,\quad z_1z_2\ne0\quad(z\in S),\quad A_\theta(S)=S
 \quad(\theta\in\R),
\]
where $z^*$ denotes conjugate transpose. Since $x=|z_1|^2$
ranges over $[x_-,x_+]$ with $x_-<x_+$ and $m\ne n$,
$|z|^2=R(x)$ is nonconstant on $S$.
Suppose that $U(S)=Y$ for some $U\in U(2)$. Then
\[
 \mathcal Q(y)=y^*(U\Lambda U^*)y
     =A|y_1|^2+D_0|y_2|^2
       +2\operatorname{Re}(b_0\overline{y_1}y_2)=C
       \quad(y\in Y),
\]
where $A,D_0>0$.

\emph{(1) Products of closed planar curves.}
Choose $t_1,t_2$ with $\eta(t_1)\ne\eta(t_2)$.
Subtracting the two identities $\mathcal Q(\gamma(s),\eta(t_j))=C$ gives
\[
 2\operatorname{Re}\bigl(b_0\overline{\gamma(s)}
                 (\eta(t_1)-\eta(t_2))\bigr)
 =-D_0\bigl(|\eta(t_1)|^2-|\eta(t_2)|^2\bigr).
\]
If $b_0\ne0$, the image of $\gamma$ lies in an affine real line,
contradicting regularity and periodicity by Rolle's theorem.
Thus $b_0=0$. Independence of
$s$ and $t$ in $A|\gamma(s)|^2+D_0|\eta(t)|^2=C$ now forces
both $|\gamma|$ and $|\eta|$ to be constant. Thus $|y|^2$ is
constant on $Y$, contradicting the variation of $|z|^2$ on $S$.

\emph{(2) Images parametrized by cosine and sine.}
For $t=0$ and $t=\pi/2$, the identity $\mathcal Q=C$ gives
\[
 A|w_1(u)|^2=C=D_0|w_2(u)|^2>0\quad(u\in I).
\]
With $H_0=\operatorname{diag}(A,D_0)$, it follows that
$y^*H_0y=C$ on $Y$, hence $z^*(U^*H_0U)z=C$ on $S$.

We claim that $\Lambda$ is the unique Hermitian matrix $H$ for which
$z^*Hz=C$ on $S$. Write
\[
 H=\begin{pmatrix}h_1&h_{12}\\\overline{h_{12}}&h_2\end{pmatrix},
 \quad h_1,h_2\in\R,\quad h_{12}\in\C.
\]
For a fixed $z\in S$, circle invariance gives
\[
 C=(A_\theta z)^*H(A_\theta z)
   =h_1|z_1|^2+h_2|z_2|^2
      +2\operatorname{Re}\bigl(h_{12}\overline{z_1}z_2
                                e^{i(n-m)\theta}\bigr)
 \quad(\theta\in\R).
\]
Since $m\ne n$ and $z_1z_2\ne0$, the last term can be
independent of $\theta$ only if $h_{12}=0$. Substituting
$|z_2|^2=(C-mx)/n$ then yields
\[
 \left(h_1-\frac mn h_2\right)x+\frac Cn h_2=C.
\]
This holds at two distinct values of $x$, so $h_2=n$ and
$h_1=m$, proving the claim.

Applying the claim to $H=U^*H_0U$ gives
\[
 U^*H_0U=\Lambda,\quad\text{equivalently}\quad H_0U=U\Lambda.
\]
Thus the columns of $U$ are eigenvectors of the diagonal matrix
$H_0$, with the distinct eigenvalues $m$ and $n$.
Its two eigenspaces are precisely the complex coordinate lines.
Hence $U$ preserves the lines
$\{z_1=0\}$ and $\{z_2=0\}$ separately or interchanges them.
It follows that $U(S)$ avoids both lines. On the other hand,
for any $u\in I$, the set $Y$ contains the nonzero points
$(w_1(u),0)$ and $(0,w_2(u))$. This contradiction proves (2).

\emph{(3) Images over real quadrics.}
If both $\lambda_j/C_0$ are positive, set
$\rho_j=\sqrt{C_0/\lambda_j}>0$. The full real constraint
set is the ellipse
\[
 (r_1,r_2)=(\rho_1\cos t,\rho_2\sin t),\quad t\in\R.
\]
With $\widetilde w_j=\rho_jw_j$, its image is exactly
\[
 Y=\{(\widetilde w_1(u)\cos t,\widetilde w_2(u)\sin t):
           u\in I,\ t\in\R\},
\]
which is excluded by (2).
If the signs of $\lambda_1/C_0$ and $\lambda_2/C_0$ differ,
the real constraint set is a hyperbola and is unbounded.
Fixing any $u_0\in I$ and using $w_j(u_0)\ne0$ gives
\[
 |(r_1w_1(u_0),r_2w_2(u_0))|^2
 \ge \min\{|w_1(u_0)|^2,|w_2(u_0)|^2\}(r_1^2+r_2^2).
\]
Thus $Y$ is unbounded, contrary to compactness of $U(S)$.
If both $\lambda_j/C_0$
are negative, the real constraint set is empty,
whereas $S$ is nonempty.
Finally, precomposition by a covering map preserves the image,
so none of the exclusions is affected by passing to coverings.
\end{proof}

\begin{corollary}\label{cor:known-examples}
The tori of Theorem~\ref{thm:weighted-circle-existence} are not
unitarily congruent to the known examples listed in the Introduction.
\end{corollary}

\begin{proof}
We apply Proposition~\ref{prop:weighted-circle-distinction}.
Products of closed Abresch--Langer curves \cite{AL86} have the form (1).

Anciaux's construction in $\C^2$ \cite{An06} is
$Y(u,s)=\gamma(u)\zeta(s)$, where $\zeta$ is a closed minimal
Legendrian curve in $S^3$. In arclength parametrization,
minimality gives $\ddot\zeta=-\zeta$, hence
\[
 \zeta(s)=v_1\cos s+v_2\sin s.
\]
The sphere and Legendrian conditions imply that $v_1,v_2\in\C^2$
are Hermitian orthonormal. A unitary transformation therefore puts
$Y$ in the form $\gamma(u)(\cos s,\sin s)$, as in (2).

The Castro--Lerma tori \cite[Proposition~3, (9)]{CL10} are given by
\[
 \Psi_\nu(s,t)=\frac1{\sqrt{-2\kappa}}
 \left(\cosh\nu\cos s\,e^{it/\sinh\nu},
       \coth\nu\sin s\,e^{i\sinh\nu\,t}\right).
\]
Here $\kappa<0$, $\nu>0$, and $\sinh^2\nu\in\mathbb Q$.
Interchanging the parameters gives the form (2).

The constructions of Joyce--Lee--Tsui \cite[Theorem~A]{JLT10}
and Nakahara \cite[Theorem~2.1]{Nak13} are given by
$(r_1w_1(u),r_2w_2(u))$ on the real constraint set in (3),
with nonzero real coefficients $\lambda_1,\lambda_2,C_0$ and
nowhere-zero functions $w_1,w_2$.
The Lee--Wang construction \cite[Proposition~2.1]{LW10} is the special case
\[
 (r_1e^{ik_1t},r_2e^{ik_2t}),\quad
 k_1r_1^2+k_2r_2^2=C_0,\quad 0\le t<2\pi,
\]
where $k_1,k_2$ are nonzero integers and $C_0\ne0$. Konno's Euclidean example
\cite[Section~3.1, Proposition~3.3]{Kon19} uses the same
circle action and real constraint set, so its image coincides
with that of the corresponding Lee--Wang construction.

Yamamoto's Euclidean construction in $\C^2$
\cite[Theorem~7.1 and Remark~7.2]{Yam16} is given by
\[
 \rho(u)\bigl(e^{i(f(u)+\nu_1)}r_1,
              e^{i(f(u)+\nu_2)}r_2\bigr),\quad
 r_1^2+r_2^2=C_0,\quad \rho(u)>0,
\]
where $\nu_1,\nu_2\in\R$ are constant phases and $C_0\ne0$.
Its image has the form in (3), with
$w_j(u)=\rho(u)e^{i(f(u)+\nu_j)}$ for $j=1,2$.
\end{proof}

\medskip
\noindent\textbf{Use of AI.}
OpenAI's Codex assisted in 
calculations, literature searches, and Lean
formalization. The author takes full responsibility for the mathematical
content. Lean~4, using mathlib, checked the formal statements and proofs.

\end{document}